\documentclass[11pt]{amsart}
\usepackage[T1]{fontenc}
\usepackage{lmodern}
\usepackage{amsmath,amssymb,mathtools,mathrsfs,booktabs,array}
\usepackage[margin=1.08in]{geometry}
\usepackage{microtype}
\usepackage[colorlinks=true,linkcolor=blue!45!black,citecolor=blue!45!black,urlcolor=blue!45!black]{hyperref}
\usepackage{xcolor}
\usepackage{tikz-cd}
\newtheorem{thm}{Theorem}[section]
\newtheorem{lem}[thm]{Lemma}

\newtheorem{rem}[thm]{Remark}

\newtheorem{definition}[thm]{Definition}
\numberwithin{equation}{section}
\newcommand{\R}{\mathbb R}

\newcommand{\Kcurv}{\mathcal K}

\allowdisplaybreaks[2]
\title[Comparisons on K\"ahler--Finsler manifolds]{Curvature and Volume Comparisons\\on K\"ahler--Finsler Manifolds}
\author{qun chen }
\address{Qun Chen: School of Mathematics and Statistics, Wuhan University, Wuhan, 430072, PR China}
\email{qunchen@whu.edu.cn}
\author{Zunpeng Zhou }
\address{Zunpeng Zhou: School of Mathematics and Statistics, Wuhan University, Wuhan, 430072, PR China}
\email{zpzhou@whu.edu.cn}
\thanks{
 This work is partially supported by National Natural Science Foundation of China (NNSFC) (Grant Nos. 12331002 and 12531002).
}
\date{November 2026}
\begin{document}

\begin{abstract}
   In this paper, we establish G\"unther-type volume comparison theorems for
strongly pseudoconvex K\"ahler--Finsler manifolds under upper bounds on mixed and weighted curvatures. The proofs are based on estimates for Jacobi fields. As an application, we obtain sufficient
conditions for the exponential growth of the fundamental group.
\end{abstract}
\maketitle
\section{Introduction}
Comparison theorems play a central role in differential geometry,
relating curvature bounds to the geometric, topological, and analytic
properties of manifolds. A classical volume comparison theorem was given by G\"unther \cite{Gunther1960}. Namely, a complete simply connected Riemann manifold  whose sectional curvature is bounded above by a negative constant will have exponential volume growth, which implies the growth of fundamental groups \cite{Milnor1968}. Ding \cite{Ding1993,Ding1994} established reverse Laplacian comparison theorems with applications to the rigidity of harmonic maps of finite energy \cite{Xin1995}. Related comparison results under mixed curvature bounds were obtained by Kura\cite{Kura2002} and Setti \cite{Setti1991}. In the K\"ahler setting, Kwong \cite{Kwong2019} derived the G\"unther-type comparison theorem.
 
In real Finsler geometry, the foundational
monograph of Bao, Chern, and Shen \cite{BaoChernShen2000} provides
a systematic account of the subject, including several classical
comparison theorems. Shen \cite{Shen1997} introduced the $S$-curvature
and established Bishop--Gromov-type volume comparison theorems,
revealing the role of volume distortion in Finsler comparison geometry.
Wu and Xin \cite{WuXin2007} developed Hessian, Laplacian, and volume
comparison theorems under various curvature assumptions. As
applications, they obtained McKean-type eigenvalue estimates and
extended Milnor's theorem on the growth of fundamental groups to
the Finsler setting. A further development was Ohta's introduction of weighted Ricci
curvature on Finsler manifolds equipped with a measure
\cite{Ohta2009}. He characterized lower weighted Ricci curvature
bounds in terms of the curvature-dimension condition, providing
a framework for volume comparison in the metric measure setting.
A systematic treatment of this theory, including Bishop--Gromov
volume comparison and Bonnet--Myers-type diameter estimates, can
be found in his monograph \cite{Ohta2021}. Weighted Ricci curvature
also enters the Finsler Bochner--Weitzenb\"ock formula \cite{OhtaSturm2014} and has
important applications to geometric analysis. For instance,
Cheng and Shen \cite{ChengShen2022} established relative volume
comparison and a sharp Poincar\'e--Lichnerowicz inequality under
lower weighted Ricci curvature bounds, and obtained a
Bonnet--Myers-type theorem under an additional global bound
on the $S$-curvature.

Interest in complex Finsler geometry was stimulated by Kobayashi's
work \cite{Kobayashi1975}, which demonstrated the relevance of
Finsler metrics to complex geometry by relating the negativity of
holomorphic vector bundles to the curvature of complex Finsler
structures. In \cite{AbatePatrizio1994}, Abate and Patrizio developed the fundamental framework for complex Finsler manifolds, including the
Chern--Finsler connection, curvature, K\"ahler conditions, and
geodesic variation formulas. Recently, Yin and Zhang \cite{YinZhang2020} established complex
Hessian and Laplacian comparison theorems for strongly convex
K\"ahler--Finsler manifolds under lower bounds on the holomorphic
bisectional curvature. As applications, they obtained 
volume comparison, diameter estimates, and eigenvalue
comparison results. Li and Qiu \cite{LiQiu2020} extended Wu's theorem to strongly convex weakly
K\"ahler--Finsler manifolds with a pole and obtained Steinness
under suitable curvature assumptions, by employing the comparison theorem in Finsler manifolds.

In this paper, we establish Günther-type volume comparison theorems for strongly pseudoconvex Kähler–Finsler manifolds under upper bounds on mixed and weighted curvatures, extending the comparison results of Wu \cite{Wu2015} and Wu and Xin \cite{WuXin2007} to the complex Finsler setting. Our proofs are based on estimates for Jacobi fields. More precisely, we introduce a family of real inner products on the tangent spaces via horizontal lifts and construct Jacobi fields using the exponential map. We then relate the volume density of the induced Riemannian metric to the prescribed volume form through the distortion.

 Let $(M^n,F)$ be a K\"ahler-Finsler manifold with Chern-Finsler connection and let $\Omega$ be its curvature operator.  Define the curvature
$$\mathcal{K}_v(U)=\Omega(U,\overline{\chi(v)})\chi(v)-\Omega(\chi(v),\bar U)\chi(v),\quad\chi(v)=v^i\delta_i,\quad\forall
v\in \tilde{M},U\in \mathcal{H}_v,$$
where $\tilde{M}=T^{1,0}M\setminus\{0\}$ and $\mathcal{H}$ is the horizontal bundle (see Section~2 for details).
For each $v\in\widetilde M$, let
\[
\mathcal N_v
:=\{U\in\mathcal H_v:
\operatorname{Re}\langle U,\chi(v)\rangle_v=0\}.
\]
We regard $\mathcal N_v$ as a real vector space endowed
with the inner product $\operatorname{Re}\langle\cdot,\cdot\rangle_v$
and write
\[
\operatorname{tr}_{\mathbb R}\mathcal K_v
:=\sum_{a=1}^{2n-1}
\operatorname{Re}\langle
\mathcal K_v E_a,E_a\rangle_v,
\]
where $\{E_a\}_{a=1}^{2n-1}$ is an orthonormal basis
of $\mathcal N_v$.
 Let 
 \begin{equation}
 \nonumber
    \operatorname{sn}_c(t)=
\begin{cases}
	\dfrac{\sinh(\sqrt{c}\,t)}{\sqrt{c}},
	& c>0,\\[6pt]
	t,  & c=0,
\end{cases}
\quad \operatorname{sn}_{\kappa,\lambda}(t)=\left(\operatorname{sn}_{\kappa}^{2n-2}(t)\operatorname{sn}_{\lambda-(2n-2)\kappa}(t)\right)^{\frac{1}{2n-1}}. 
 \end{equation}
For $p\in M$ and $r>0$, set
\[
    D_p(r):=\{Y\in T_{\mathbb R,p}M:
    F(p,\Phi(Y))<r\},
\]
where $\Phi(Y)=Y^{1,0}$.
Following \cite{Li2024}, we define the injectivity radius
at $p$ by
\[
    i_p:=\sup\left\{r>0:
    \exp_p|_{D_p(r)}
    \text{ is a diffeomorphism onto its image}\right\}.
\]
For $0<r<i_p$, we call
\[
    B_p(r):=\exp_p(D_p(r))
\]
the geodesic ball of radius $r$ centered at $p$, which is a subset of the distance ball.
Let $S$ be the $S$-curvature of $(M,F,d\mu)$.  Our main results are formulated as follows.
\begin{thm}
\label{thm1.1} 
Let $(M^n,F,d\mu)$ be a strongly pseudoconvex K\"ahler--Finsler
manifold  with arbitrary volume measure. Fix $p\in M$ and denote by $i_p$ the injectivity
radius at $p$. Suppose that along every unit-speed geodesic
$\gamma$ emanating from $p$, the following curvature bounds hold:
\begin{equation}
    \operatorname{Re}\langle\mathcal K_v U,U\rangle_v
    \leq -\kappa\langle U,U\rangle_v, \forall U\in\mathcal N_v,
    \qquad
    |S(v)|\leq\Lambda,
\end{equation}
\begin{equation}
    \operatorname{tr}_{\mathbb R}\mathcal K_v\leq -\lambda,
\end{equation}
where $v(t)=(\dot\gamma(t))^{1,0}$,
and $\kappa,\lambda,\Lambda$ are constants satisfying
$\lambda\geq(2n-1)\kappa\geq0$ and $\Lambda\geq0$.
Then the function
\[
    \frac{\mu(B_p(r))}
    {\displaystyle\int_0^r e^{-\Lambda t}
    \mathrm{sn}_{\kappa,\lambda}^{2n-1}(t)\,dt}
\]
is nondecreasing on $(0,i_p)$.
Moreover, if $i_p=\infty$, then
\begin{equation}
\nonumber
    \liminf_{R\to\infty}
    \frac{\log\mu(B_p(R))}{R}
    \geq
    (2n-2)\sqrt{\kappa}
    +\sqrt{\lambda-(2n-2)\kappa}
    -\Lambda.
\end{equation}
\end{thm}
When $F$ is strongly convex, the curvature conditions in
Theorem~1.1 are closely related to the flag curvature and
the Ricci curvature of the underlying real Finsler metric.
For a detailed discussion of the relationship between real
and complex Finsler curvatures, we refer to
\cite{LiQiuZhong2023}. The next theorem extends
the  volume comparison theorem of
Wu~\cite{Wu2015} to strongly pseudoconvex
K\"ahler--Finsler manifolds under mixed weighted curvature bounds.
\begin{thm}\label{thm1.2}
Let $(M^n,F,d\mu)$ be a strongly pseudoconvex
K\"ahler--Finsler manifold with an arbitrary
 volume measure. Fix $p\in M$ and
denote by $i_p$ the injectivity radius at $p$.
Suppose that for some $1<N<2n$, the following weighted
curvature bounds hold along every unit-speed geodesic
$\gamma$ emanating from $p$:
\begin{equation}
    \operatorname{Re}\langle\mathcal K_v U,U\rangle_v
    +\frac{1}{2n-1}
    \left(\dot S(v)+\frac{S^2(v)}{2n-N}\right)
    \langle U,U\rangle_v
    \leq -\frac{N-1}{2n-1}\kappa\langle U,U\rangle_v,
    \quad \forall U\in\mathcal N_v,\\    
\end{equation}
\begin{equation}
    \operatorname{tr}_{\mathbb R}\mathcal K_v
    +\dot S(v)+\frac{S^2(v)}{2n-N}
    \leq -\frac{N-1}{2n-1}\lambda,
\end{equation}
where $v(t)=(\dot\gamma(t))^{1,0}$,$\dot S(v(t))=\frac{d}{dt}S(v(t))$ and
$\lambda\geq(2n-1)\kappa\geq0$.
Then the function
\[
    \frac{\mu(B_p(r))}
    {\displaystyle\int_0^r
    \mathrm{sn}_{\kappa,\lambda}^{N-1}(t)\,dt}
\]
is nondecreasing on $(0,i_p)$.
\end{thm}
\begin{rem}
   In Theorem \ref{thm1.1} and Theorem \ref{thm1.2}, 	when $\lambda=(2n-1)\kappa$, the  inequalities  (1.2) and
	(1.4) follow  from the inequalities (1.1) and (1.3) respectively by taking the real trace
	over $\mathcal N_v$. Thus, in this case, it suffices to
	assume  (1.1) in Theorem \ref{thm1.1} and (1.3) in Theorem \ref{thm1.2}.
	When $\lambda>(2n-1)\kappa$, the additional trace bound
	yields a sharper volume comparison than that obtained
	from the first curvature bound alone.
\end{rem}

\section{Preliminaries}

Let $(M^n,J)$ be a complex manifold with $\dim_{\mathbb C}M=n$
and complex structure $J$. Let
$\pi\colon T^{1,0}M\to M$ be the holomorphic tangent bundle of $M$.
Let $(z^1,\ldots,z^n)$ be a local complex coordinate system on $M$.
A tangent vector $v\in T_z^{1,0}M$ can be expressed as
\[
  v=v^i\frac{\partial}{\partial z^i}.
\]
Then $(z,v)$ is a local complex coordinate system on $T^{1,0}M$.
Let $\widetilde M=T^{1,0}M\setminus\{0\}$ denote the holomorphic
tangent bundle with its zero section removed.

\begin{definition}[\cite{AbatePatrizio1994}]
A \emph{complex Finsler metric} on a complex manifold $M$ is a
continuous function
\[
  F\colon T^{1,0}M\longrightarrow[0,+\infty)
\]
satisfying the following properties:
\begin{enumerate}
  \renewcommand{\labelenumi}{(\roman{enumi})}
  \item $G=F^2(z,v)$ is smooth on $\widetilde M$.
  \item $G(z,v)\geq0$, with equality if and only if $v=0$.
  \item $G(z,\lambda v)=|\lambda|^2G(z,v)$ for all
        $(z,v)\in T^{1,0}M$ and
        $\lambda\in\mathbb C\setminus\{0\}$.
\end{enumerate}
The pair $(M,F)$ is called a \emph{complex Finsler manifold}.
\end{definition}

In this paper, subscripts on $G$ denote derivatives with respect to
the fiber variables $v$ and $\bar v$:
\begin{align*}
  G_i
    =\dot\partial_i G
      =\frac{\partial G}{\partial v^i},
  \qquad
  G_{\bar i}
    &=\dot\partial_{\bar i}G
      =\frac{\partial G}{\partial\bar v^i},
  \qquad
  G_{i\bar j}
    =\dot\partial_i\dot\partial_{\bar j}G
      =\frac{\partial^2G}{\partial v^i\partial\bar v^j}.
\end{align*}
Indices after a semicolon denote derivatives with respect to the
base variables $z$ and $\bar z$:
\begin{align*}
  G_{;i}
    =\partial_i G
      =\frac{\partial G}{\partial z^i},
 \qquad
  G_{;i\bar j}
    =\partial_i\partial_{\bar j}G
      =\frac{\partial^2G}{\partial z^i\partial\bar z^j},
 \qquad
  G_{i;\bar j}
  =\dot\partial_i\partial_{\bar j}G
      =\frac{\partial^2G}{\partial v^i\partial\bar z^j}.
\end{align*}

\begin{definition}[\cite{AbatePatrizio1994}]
A complex Finsler metric $F$ is said to be \emph{strongly pseudoconvex}
if the Levi matrix $(G_{i\bar j})$ is positive definite on
$\widetilde M$.
\end{definition}
The real-linear isomorphism
\begin{equation}
  \Phi:T_{\R}M\longrightarrow T^{1,0}M,
 \qquad \Phi (Y)=Y^{1,0}=\tfrac12(Y-iJY),\qquad
 \Phi^{-1}(U)=U+\bar U,
\end{equation}
will always be used when passing between real and complex tangent
vectors. Define the real homogeneous length function  by
\begin{equation}
\nonumber
 F^o(Y)=F(\Phi(Y)).
\end{equation}
  We say that a complex metric $F$ is strongly convex if $F^o$ is a real Finsler metric. In general, strong pseudoconvexity does not imply
strong convexity.

Let $(G^{\bar j i})$ denote the inverse matrix
of $(G_{i\bar j})$. The coefficients of the
 nonlinear connection are given by
\[
N^i_j=G^{\bar{k}i}G_{\bar{k};j},
\]
We define
\[
\delta_i
:=\frac{\delta}{\delta z^i}
=\frac{\partial}{\partial z^i}
-N^j_i\frac{\partial}{\partial v^j},
\qquad
\delta v^i=dv^i+N^i_j\,dz^j.
\]
Then we have the decomposition
\[
T^{1,0}\widetilde M=\mathcal H\oplus\mathcal V,
\]
where
\[
\mathcal H
=\operatorname{span}_{\mathbb C}
\left\{\frac{\delta}{\delta z^i}\right\}_{i=1}^{n},
\qquad
\mathcal V
=\operatorname{span}_{\mathbb C}
\left\{\frac{\partial}{\partial v^i}\right\}_{i=1}^{n}
\]
are called the horizontal and vertical bundles, respectively.
The dual coframe of the adapted frame
$\{\delta_i,\dot\partial_i\}_{i=1}^n$
is given by
$\{dz^i,\delta v^i\}_{i=1}^n$.
For each $v\in\widetilde M$ with $\pi(v)=z$, the
restriction
\[
d\pi_v|_{\mathcal H_v}:
\mathcal H_v\longrightarrow T_z^{1,0}M
\]
is a complex-linear isomorphism. Its inverse defines
the horizontal lift at $v$, namely,
\[
T_z^{1,0}M\longrightarrow\mathcal H_v,
\qquad
X=X^i\partial_i
\longmapsto
X^H=X^i\delta_i.
\]
In particular, the horizontal lifting of $v\in\tilde{M}$ is
given by
\[
\chi(v):=v^H=v^i\delta_i.
\]

The strongly pseudoconvex complex Finsler metric $F$ induces a Hermitian metric on
$T^{1,0}\widetilde M$:
\[
h
=
G_{i\bar{j}}(z,v)\,dz^i\otimes d\bar z^j
+
G_{i\bar{j}}(z,v)\,\delta v^i\otimes\delta\bar v^j.
\]
Namely, for $v\in\widetilde M$ and
\[
X=X^i\frac{\delta}{\delta z^i},
\qquad
Y=Y^i\frac{\delta}{\delta z^i},
\qquad
Z=Z^i\frac{\partial}{\partial v^i},
\qquad
W=W^i\frac{\partial}{\partial v^i},
\]
we have
\[
\langle X,Y\rangle_v
=G_{i\bar{j}}(v)X^i\overline{Y^j},
\qquad
\langle Z,W\rangle_v
=G_{i\bar{j}}(v)Z^i\overline{W^j},
\qquad
\mathcal H\perp\mathcal V.
\]
 Define the  real
part of $h$ in $\mathcal{H}_{\mathbb{R},v}=\{X+\bar{X}:X\in\mathcal{H}_v\},v\in\tilde{M}$ by
\begin{equation}
 	H_v(X+\overline X,Y+\overline Y)
	:=\operatorname{Re}\langle X,Y\rangle_v,
	\qquad X,Y\in\mathcal H_v.
\end{equation}
If $F$ is strongly pseudoconvex, $H_{v}$ is positive definite on $\mathcal{H}_{\R,v}$.
There exists a unique connection $\nabla$ on the vertical
holomorphic bundle $\mathcal V$ satisfying
\[
\nabla\bigl(h|_{\mathcal V}\bigr)=0,
\qquad
\nabla^{0,1}=\bar\partial_{\mathcal V}.
\]
It is called the Chern--Finsler connection.
Via the natural identification
\[
\Theta:\mathcal V\longrightarrow\mathcal H,
\qquad
\Theta\left(\frac{\partial}{\partial v^i}\right)
=\frac{\delta}{\delta z^i},
\]
it induces a connection on $\mathcal H$ by
\[
\nabla_X^{\mathcal H}Y
=
\Theta\left(
\nabla_X^{\mathcal V}(\Theta^{-1}Y)
\right),
\]
and hence extends to a connection on
$T^{1,0}\widetilde M=\mathcal H\oplus\mathcal V$,
still denoted by $\nabla$, which is compatible with $h$.
Its connection $1$-forms in the adapted frame are
\[
\omega^i_j
=
\Gamma^i_{j;k}\,dz^k
+
C^i_{jk}\,\delta v^k,
\]
where
\[
\Gamma^i_{j;k}
=
G^{\bar{\ell}i}\,
\delta_k\bigl(G_{j\bar{\ell}}\bigr),
\qquad
C^i_{jk}
=
G^{\bar{\ell}i}G_{j\bar{\ell}k}.
\]
Equivalently,
\[
\nabla\left(\frac{\partial}{\partial v^j}\right)
=
\omega^i_j\otimes\frac{\partial}{\partial v^i},
\qquad
\nabla\left(\frac{\delta}{\delta z^j}\right)
=
\omega^i_j\otimes\frac{\delta}{\delta z^i}.
\]
\begin{definition}[\cite{AbatePatrizio1994}]
    A strongly pseudoconvex complex Finsler metric $F$ is called strongly K\"ahler, K\"ahler, weakly K\"ahler if $\Gamma^i_{j;k}=\Gamma^i_{k;j}$,$(\Gamma^i_{j;k}-\Gamma^i_{k;j})v^j=0,G_i(\Gamma^i_{j;k}-\Gamma^i_{k;j})v^j=0$ hold respectively. Additionally, if $F$ is K\"ahler-Finsler and $\Gamma^i_{j;k}(z,v)=\Gamma^i_{j;k}(z)$, it is called K\"ahler-Berwald.
\end{definition}
In the complex Finsler setting, the K\"ahler condition imposes strong restrictions. Actually, K\"ahler-Finsler is strongly K\"ahler-Finsler (see \cite{ChenShen2009}). Recently, Ge and Zhou \cite{GeZhou2026} and, independently, Li and Qiu \cite{LiQiu2026} established the equivalence between the Kähler-Finsler and Kähler-Berwald conditions.
\begin{lem}[\cite{GeZhou2026, LiQiu2026}]
   Every strongly pseudoconvex K\"ahler-Finsler metric is K\"ahler-Berwald.
\end{lem}
Using the decomposition
$T^{1,0}\widetilde M=\mathcal H\oplus\mathcal V$,
the curvature forms 
$\Omega^i_j=\bar\partial\omega^i_j$ of $\nabla$
 split into four components, namely the
$h\bar h$-, $v\bar h$-, $h\bar v$-, and $v\bar v$-curvatures:
\begin{equation}
	\begin{aligned}
		\Omega^i_j
		={}&R^i_{j;k\bar l}\,
		dz^k\wedge d\bar z^{\,l}
		+S^i_{jk;\bar l}\,
		\delta v^k\wedge d\bar z^{\,l}\\
		&+P^i_{j\bar l;k}\,
		dz^k\wedge\delta\bar v^{\,l}
		+Q^i_{jk\bar l}\,
		\delta v^k\wedge\delta\bar v^{\,l},
	\end{aligned}
\end{equation}
where
\begin{equation}
	\begin{aligned}
		R^i_{j;k\bar l}
		&=
		-\left(
		\frac{\delta\Gamma^i_{j;k}}{\delta\bar z^{\,l}}
		+C^i_{js}\frac{\delta N^s_k}{\delta\bar z^{\,l}}
		\right),
		&
		S^i_{jk;\bar l}
		&=
		-\frac{\delta C^i_{jk}}{\delta\bar z^{\,l}},
		\\[6pt]
		P^i_{j\bar l;k}
		&=
		-\left(
		\frac{\partial\Gamma^i_{j;k}}{\partial\bar v^{\,l}}
		+C^i_{js}\frac{\partial N^s_k}{\partial\bar v^{\,l}}
		\right),
		&
		Q^i_{jk\bar l}
		&=
		-\frac{\partial C^i_{jk}}{\partial\bar v^{\,l}}.
	\end{aligned}
\end{equation}
When  $F$ is a K\"ahler-Finsler metric, by Lemma~2.4, the $v\bar h$- and $h\bar v$- curvatures vanish. In this paper, we always assume that $F$ is a strongly pseudoconvex K\"ahler-Finsler metric. For any horizontal vector fields
$X,Y,Z,W\in\Gamma(\mathcal H)$, we have
\begin{equation}
	\left\langle\Omega(X,\bar Y)Z,W\right\rangle_v
	=
	R_{i\bar j;k\bar l}\,
	X^k\overline{Y^l}\,Z^i\overline{W^j},
\end{equation}
where
\[
R_{i\bar j;k\bar l}
=
G_{s\bar j}\,R^s_{i;k\bar l}.
\]
Define the radial curvature operator
$$\mathcal{K}_v(U)=\Omega(U,\overline{\chi(v)})\chi(v)-\Omega(\chi(v),\bar U)\chi(v),\quad\forall
v\in \tilde{M},U\in\Gamma(\mathcal{H}).$$

If $F$ is strongly convex, the relationship between
the curvature operator  $\mathcal{K}$ and the curvature operator of $F^o$ has been
studied in \cite{LiQiuZhong2023} (see Theorem~5.10). Given an arbitrary volume form $d\mu=(\frac{\sqrt{-1}}{2})^n\sigma(z)dz^1\wedge d\bar z^1\wedge\cdots\wedge d z^n\wedge d\bar z^n$ and a vector $v\in T^{1,0}_zM\setminus\{0\}$, we define the distortion 
\[
\tau(z,v)=\log\frac{\det(G_{i\bar{j}}(z,v))}{\sigma(z)}.
\]
Let $\gamma(t)$ be a geodesic with $\gamma(0)=z,\dot\gamma^{1,0}(0)=v$. The S-curvature is defined by 
\[
\left.S(z,v)=\frac{d}{dt}\right|_{t=0}\tau(\gamma(t),\dot\gamma^{1,0}(t)).
\]
\section{Volume comparison }
In this section, we always assume that $(M,F) $ is a K\"ahler-Finsler manifold. Fix $p\in M$ and let $\operatorname{exp}_p$ be the exponential map of $M$ at $p$. Consider the geodesic $\gamma(t):[0,t_0]\rightarrow M$ from $p$
$$\gamma(t)=\operatorname{exp}_p(t\theta),\quad\dot\gamma(0)=\theta,\quad F(p,\Phi(\theta))=1.$$
Let $v_0=(p,\theta^{1,0})$. Define a horizontal lifting in $T_{\mathbb{R},p}M$ by
\[
L:T_{\mathbb R,p}M\longrightarrow\mathcal H_{\mathbb R,v_0},
\qquad
L(X)=(\Phi(X))^H+
\overline{(\Phi(X))^H}.
\]
Pulling back $H_{v_0}$ via $L$, we obtain a real inner
product on $T_{\mathbb R,p}M$ given by
$$\left.\langle X\right| Y\rangle_\theta=H_{v_0}(L(X),L(Y))=\operatorname{Re}\langle\Phi(X)^H,\Phi(Y)^H\rangle_{v_0}.$$
Actually, we have the isometry in the diagram
\begin{equation}
\nonumber
\begin{tikzcd}[column sep=large, row sep=large]
	(\mathcal H_{\mathbb R,v_0},H_{v_0})
	\arrow[r,"{(\cdot)^{1,0}}"]
	&
	(\mathcal H_{v_0},\operatorname{Re}h)
	\\
	(T_{\mathbb R,p}M,\langle\cdot\mid\cdot\rangle_\theta)
	\arrow[u,"L"]
	\arrow[r,"\Phi"']
	&
	(T_p^{1,0}M,\operatorname{Re}(G_{i\bar j}(v_0)))
	\arrow[u,"{(\cdot)^H}"']
\end{tikzcd}
\end{equation}

Let $\theta^\perp=\{e\in T_{\mathbb{R},p}M:\left.\langle e \right| \theta\rangle_\theta=0\}$. Choose a basis $\{e_1,\cdots,e_{2n-1}\} $ in $\theta^\perp$, so that
$\left.\langle e_a\right|e_b\rangle_\theta=\delta_{ab}.$
Let $v=\Phi(\dot\gamma(t))=\dot\gamma^{1,0}(t), T=\chi(v)+\overline{\chi(v)}.$
 We define  variations of the geodesic $\gamma(t)$  by $\gamma_a(s,t):(-\varepsilon,\varepsilon)\times[0,t_0]\rightarrow M$
 $$\gamma_a(s,t)=\operatorname{exp}_p\left(\frac{t(\theta+se_a)}{F(p,\Phi(\theta+se_a))}\right),\quad a=1,\cdots,2n-1.$$
 We have the variation fields
$$\left.X_a(t)=\frac{\partial }{\partial s}\right|_{s=0}\gamma_a(s,t)=d(\operatorname{exp}_p)_{t\theta}(te_a) ,\quad U_a(t)=\Phi( X_a(t)),\quad a=1,\cdots,2n-1.$$

\begin{lem}
 Let $\gamma(t)$ and $U_a(t)$ be as above. We have
\begin{equation}
\operatorname{Re}\langle\nabla_{T}U^H_a,\chi(v)\rangle_v=\operatorname{Re}\langle U^{H}_a,\chi(v)\rangle_v=0.
\end{equation}
\end{lem}
\begin{proof}
   Let $\gamma_{a,s}(t)=\gamma_a(s,t)$. For each fixed $s$, $\gamma_{a,s}$ is a geodesic. Denote $v_{a,s}=(\frac{d}{d t}\gamma_{a,s})^{1,0},T_{a,s}=\chi(v_{a,s})+\overline{\chi(v_{a,s})}$ and $U_{a,s}=\left(\frac{\partial}{\partial s}\gamma_{a,s}\right)^{1,0}$.
   Since $(M,F)$ is a K\"ahler-Finsler manifold, $\gamma_{a,s}(t)$ satisfies the geodesic equation 
   $$\nabla_{T_{a,s}} \chi(v_{a,s})=0.$$
   Then, along $\gamma_{a,s}(t)$, 
   \begin{equation}
   \nonumber
           \frac{\partial}{\partial t}\langle\chi(v_{a,s}),\chi(v_{a,s})\rangle_{v_{a,s}}=2\operatorname{Re}\langle\nabla_{T_{a,s}}\chi(v_{a,s}),\chi(v_{a,s})\rangle_{v_{a,s}}=0,
   \end{equation}
   which implies $\langle\chi(v_{a,s}),\chi(v_{a,s})\rangle_{v_{a,s}}\equiv1$.
   Therefore, we have
   \begin{equation}
   \nonumber
   \begin{aligned}
        0=\frac{\partial}{\partial s}\langle\chi(v_{a,s}),\chi(v_{a,s})\rangle_{v_{a,s}}&=2\operatorname{Re}\left(\langle\nabla_{U^H_{a,s}}\chi(v_{a,s}),\chi(v_{a,s})\rangle_{v_{a,s}}+\langle\nabla_{\overline{U^H_{a,s}}}\chi(v_{a,s}),\chi(v_{a,s})\rangle_{v_{a,s}}\right)\\
        &=2\operatorname{Re}\left(\langle\nabla_{\chi(v_{a,s})}U^H_{a,s},\chi(v_{a,s})\rangle_{v_{a,s}}+\langle[U^H_{a,s},\chi(v_{a,s})],\chi(v_{a,s})\rangle_{v_{a,s}}\right.\\
       &\left.+\langle\nabla_{\overline{U^H_{a,s}}}\chi(v_{a,s}),\chi(v_{a,s})\rangle_{v_{a,s}}\right)\\
        &=2\operatorname{Re}\left(\langle\nabla_{\chi(v_{a,s})}U^H_{a,s},\chi(v_{a,s})\rangle_{v_{a,s}}+\langle\nabla_{\overline{\chi(v_{a,s})}}U^H_{a,s},\chi(v_{a,s})\rangle_{v_{a,s}}\right)\\
        &=2\operatorname{Re}\langle\nabla_{T_{a,s}}U^H_{a,s},\chi(v_{a,s})\rangle_{v_{a,s}}.       
   \end{aligned}
   \end{equation}
  Here we have used the identity $[U^H_{a,s},\chi(v_{a,s})]+\nabla_{\overline{U^H_{a,s}}}\chi(v_{a,s})=\nabla_{\overline{\chi(v_{a,s})}}U^H_{a,s}$ (see Theorem~2.4.1 in \cite{AbatePatrizio1994}). Evaluating at \(s=0\) yields
   $$\operatorname{Re}\langle\nabla_{T}U^H_a,\chi(v)\rangle_v=0.$$
   Finally, we can find
   $$\frac{\partial}{\partial t}\operatorname{Re}\langle U^{H}_a,\chi(v)\rangle_v=\operatorname{Re}\left(\langle\nabla_{T}U^H_a,\chi(v)\rangle_v+\langle U^H_a,\nabla_T\chi(v)\rangle_v\right)=0.$$
  We conclude that $\operatorname{Re}\langle U^{H}_a,\chi(v)\rangle_v=\operatorname{Re}\langle U^{H}_a(0),\chi(v_0)\rangle_{v_0}=0$
\end{proof}
\begin{lem}
Along the geodesic $\gamma(t)$, the horizontal lifts
$U_a^H(t)$, $a=1,\ldots,2n-1$, satisfy the Jacobi equation
\begin{equation}
\nabla_T\nabla_{T}U_a^H+\Kcurv_vU_a^H=0.
\end{equation}
\end{lem}
\begin{proof}
    By the K\"ahler condition and the commutation identity
used in the proof of Lemma~3.1, we have
    $$\nabla_T U^H_a=\nabla_{\chi(v)}U^H_a+\nabla_{\overline{\chi(v)}}U^H_a=\nabla_{U^H_a}\chi(v)+\nabla_{\overline{U^H_a}}\chi(v)=\nabla_{U^H_a+\overline{U^H_a}}\chi(v).
    $$
    Since $\gamma(t)$ is a geodesic, it follows that 
    $$\nabla_T\chi(v)=0.$$
    Then, we obtain
    \begin{equation}
    \begin{aligned}      
    \nabla_T\nabla_{T}U_a^H&=\nabla_T\nabla_{U^H_a+\overline{U^H_a}}\chi(v)-\nabla_{U^H_a+\overline{U^H_a}}\nabla_T\chi(v)\\
    &=\Omega(T,U_a^H+\overline{U^H_a})\chi(v)+\nabla_{[T,U^H_a+\overline{U^H_a}]}\chi(v)\\    
    &=\Omega(\chi(v),\overline{U^H_a})\chi(v)-\Omega(U^H_a,\overline{\chi(v)})\chi(v)\\
    &=-\mathcal{K}_vU^H_a.      
    \end{aligned}     
    \end{equation}
    In the third equality, we have used the fact that
$\Omega$ is of type $(1,1)$, together with 
$[T,U_a^H+\overline{U_a^H}]\in\mathcal{V}\oplus\bar{\mathcal{V}}$
and the homogeneity relation $C^i_{jk}(z,v)v^j=0$.
\end{proof}

    Let $E_a(t)\in\mathcal H_{v(t)}$, $a=1,\ldots,2n-1$, be
the parallel vector fields determined by
\[
\nabla_T E_a=0,
\qquad
E_a(0)=(\Phi(e_a))^H.
\]
Since the connection is compatible with the Hermitian metric
and $\nabla_T\chi(v)=0$, we have
\[
\frac{d}{dt}\operatorname{Re}
\langle E_a,E_b\rangle_{v}=0,
\qquad
\frac{d}{dt}\operatorname{Re}
\langle E_a,\chi(v)\rangle_{v}=0.
\]
The initial conditions therefore give
\[
\operatorname{Re}\langle E_a,E_b\rangle_{v}
=\left.\langle e_a\right|e_b\rangle_\theta=\delta_{ab},
\qquad
\operatorname{Re}\langle E_a,\chi(v)\rangle_{v}
=0.
\]
Recall that
\[
\mathcal N_{v(t)}
:=
\left\{
Z\in\mathcal H_{v(t)}:
\operatorname{Re}\langle Z,\chi(v(t))\rangle_{v}=0
\right\}.
\]
This is a real vector space of dimension $2n-1$.
Thus $E_1(t),\ldots,E_{2n-1}(t)$ form a real orthonormal basis
of $\mathcal N_{v(t)}$.
By Lemma~3.1, $U_a^H(t)\in\mathcal N_{v(t)}$.
Consequently, there is a unique real matrix
$A(t)=(A_{ab}(t))_{a,b=1}^{2n-1}$ such that
\[
U_a^H(t)=\sum_{b=1}^{2n-1} A_{ba}(t)E_b(t),
\qquad
A_{ba}(t)
=
\operatorname{Re}\langle U_a^H(t),E_b(t)\rangle_{v}.
\]
Since the frame is parallel, differentiation gives
\[
\nabla_T U_a^H
=
\sum_{b=1}^{2n-1} A_{ba}'E_b,
\qquad
\nabla_T\nabla_T U_a^H
=
\sum_{b=1}^{2n-1} A_{ba}''E_b.
\]
Since $\mathcal K_v$ is real-linear, taking  the inner product of the Jacobi equation
in Lemma~3.2 with $E_b$ yields
\[
A_{ba}''
+
\sum_{c=1}^{2n-1} K_{bc}A_{ca}
=0,
\]
where
\[
K_{bc}(t)=\operatorname{Re}\langle\mathcal{K}_vE_c(t),E_b(t)\rangle_v.
\]
The initial conditions are
\[
U_a^H(0)=0,\qquad(\nabla_TU_a^H)(0)=(\Phi(e_a))^H=E_a(0),
\]
which implies $A(0)=0,A'(0)=I.$
\begin{lem}
    Let $q(t)=\sqrt{\det[\operatorname{Re}\langle U^H_a(t),U^H_b(t)\rangle_v]^{2n-1}_{a,b=1}}=|\det A|.$ Suppose that along the geodesic $\gamma(t)$ we have 
    \[
    \operatorname{Re}\langle\mathcal{K}_vU,U\rangle_v\le-\kappa\langle U,U\rangle_v,\quad\forall U\in\mathcal{N}_{v(t)},\quad \sum^{2n-1}_{a=1}\operatorname{Re}\langle\mathcal{K}_v E_a(t),E_a(t)\rangle_v\le-\lambda,
    \]
       where $\lambda\geq(2n-1)\kappa\geq0$.
 Then, for all $0<t<i_p$, we have
    \[
     (\log q(t))'\ge (\log \operatorname{sn}^{2n-1}_{\kappa,\lambda}(t))'.
    \]
\end{lem}
\begin{proof}
    Since $t<i_p$, the Jacobi matrix $A(t)$ is nonsingular.
Set $B(t)=A'(t)A^{-1}(t)$.  We have that $B(t)$ satisfies the Riccati equation
    \[
    B'(t)+B^2(t)+K=0.
    \]
  We do not assume that \(K\) is symmetric. Taking the symmetric part of the Riccati equation, we obtain
  \begin{equation}
  \label{Riccati}
      \left(\frac{B+B^{\mathsf T}}{2}\right)'+\left(\frac{B+B^{\mathsf T}}{2}\right)^2+\frac{K+K^{\mathsf T}}{2}+\left(\frac{B-B^{\mathsf T}}{2}\right)^2=0.
  \end{equation}

  Since $A''+KA=0$ and $K$ is smooth at $t=0$, we have
\[
A''(0)=0,\qquad A'''(0)=-K(0).
\]
Consequently,
\[
A(t)=tI-\frac{t^3}{6}K(0)+O(t^4),
\qquad
A'(t)=I-\frac{t^2}{2}K(0)+O(t^3).
\]
In particular
\[
A(t)^{-1}
=\frac1t\left(I+\frac{t^2}{6}K(0)+O(t^3)\right).
\]
For $c\geq0$, set
$h_c(t)=\operatorname{sn}_c'(t)/\operatorname{sn}_c(t)$.
Combining the above expansions with the expansion of
$h_\kappa$ at $t=0$, we obtain
\[
\frac{B(t)+B^{\mathsf T}(t)}{2}-h_\kappa(t)I
=-\frac{t}{3}\left(\frac{K(0)+K^{\mathsf T}(0)}{2}+\kappa I\right)+O(t^2),
\]
and hence
\[
\lim_{t\rightarrow0^+}
\left(\frac{B(t)+B^{\mathsf T}(t)}{2}-h_\kappa(t)I\right)=0.
\]
  
 Since $(\frac{B-B^{\mathsf T}}{2})^2$ is negative semidefinite, according to the matrix Riccati comparison theorem in \cite{EschenburgHeintze1990}, we have 
  $$\frac{B(t)+B^{\mathsf T}(t)}{2}\ge h_\kappa(t)I.$$
   Let $m(t)=\operatorname{tr}B(t)=\operatorname{tr}\left(\frac{B(t)+B^{\mathsf T}(t)}{2}\right)\ge(2n-1)h_\kappa$. Taking the trace of \eqref{Riccati} and by the 
curvature assumption, we obtain
   \[
   m'(t)+\operatorname{tr}\left[\left(\frac{B(t)+B^{\mathsf T}(t)}{2}\right)^2\right]-\lambda\ge0.
   \]
  Applying Lemma~1 of~\cite{Kura2002} to the eigenvalues
of $\frac{B(t)+B^{\mathsf T}(t)}{2}$, we have
   \begin{equation}
       \nonumber
       \begin{aligned}
           m(t)&\ge(2n-2)h_\kappa+\sqrt{\operatorname{tr}\left[\left(\frac{B(t)+B^{\mathsf T}(t)}{2}\right)^2\right]-(2n-2)h_\kappa^2}\\
           &\ge(2n-2)h_\kappa+\sqrt{-m'(t)+\lambda-(2n-2)h_\kappa^2}.
       \end{aligned}
   \end{equation} 
   Denote $\zeta(t)=m(t)-(2n-2)h_\kappa$. We obtain
   \[
   \zeta'(t)+\zeta^2(t)\ge \lambda-(2n-2)\kappa.
   \]
  The scalar Riccati comparison theorem yields
   \[
   \zeta(t)\ge h_{\lambda-(2n-2)\kappa},\quad m(t)\ge (2n-2)h_\kappa+h_{\lambda-(2n-2)\kappa}.
   \]
   Since $(\log q)'=m(t)$, we conclude
   \[
     (\log q(t))'\ge (\log \operatorname{sn}^{2n-1}_{\kappa,\lambda}(t))'.
   \]
\end{proof}
\begin{proof}[Proof of Theorem~\ref{thm1.1}]
	Fix $0<R<i_p$ and let $(r,\theta)$ be geodesic polar
	coordinates on $B_p(R)\setminus\{p\}$. At $x=\operatorname{exp}_p(r\theta)=\gamma_\theta(r)$, set
	$v=v(r,\theta)=\Phi(\dot\gamma_\theta(r))$.
	The radial direction $v$ determines a Riemannian metric
	$g^{(p)}$ on $B_p(R)\setminus\{p\}$ by
	\[
	g^{(p)}_x(X,Y)
	:=\left.\langle X\right|Y\rangle_{\dot{\gamma}_\theta(r)}=\operatorname{Re}\langle(\Phi(X))^H,(\Phi(Y))^H\rangle_v,
	\qquad X,Y\in T_{\mathbb R,x}M.
	\]
	Let $dV_{g^{(p)}}$ be its Riemannian volume form.
Let $\{e_a\}_{a=1}^{2n-1}$ be the orthonormal basis of
	$\theta^\perp$ chosen above. By the construction of the Jacobi fields,
	\[
	X_a(r)=d(\exp_p)_{r\theta}(re_a),
	\quad U_a(r)=\Phi(X_a(r)),\qquad a=1,\ldots,2n-1.
	\]
	Since $\gamma_\theta(r)$ is of unit speed and
	$\operatorname{Re}\langle U_a^H,\chi(v)\rangle_v=0$
	by Lemma~3.1, the volume form $dV_{g^{(p)}}$ is given by
	\[
	\begin{aligned}
		dV_{g^{(p)}}
		&=\sqrt{\det\bigl[
			\operatorname{Re}\langle U_a^H(r),U_b^H(r)\rangle_v
			\bigr]_{a,b=1}^{2n-1}}\,dr\wedge d\theta\\
		&=q(r,\theta)\,dr\wedge d\theta.
	\end{aligned}
	\]
	Since the volume density of $g^{(p)}$ in the underlying
	real coordinates is $\det(G_{i\bar j}(x,v))$, the
	definition of the distortion yields
	\begin{equation}
		\begin{aligned}
			d\mu
			&=e^{-\tau(x,v)}dV_{g^{(p)}}\\
			&=e^{-\tau(x,v)}q(r,\theta)\,dr\wedge d\theta\\
			&:=\sigma_p(r,\theta)\,dr\wedge d\theta.
		\end{aligned}
	\end{equation}
	Consequently, the volume of $B_p(R)$ with respect to
	$d\mu$ is given by
	\[
	\mu(B_p(R))
	=\int_0^R\int_{\partial D_p(1)}
	\sigma_p(r,\theta)\,d\theta\,dr.
	\]
   
Then, since $|S|\le\Lambda$, we derive

\[
\frac{\partial}{\partial r}\log\sigma_p(r,\theta)=\frac{\partial}{\partial r}\log q(r,\theta)-S(\gamma_{\theta}(r),v(r,\theta))\ge\frac{\partial}{\partial r}\log (e^{-\Lambda r}\operatorname{sn}^{2n-1}_{\kappa,\lambda}).
\]
Therefore, the function 
\[
\frac{\sigma_p}{e^{-\Lambda r}\operatorname{sn}^{2n-1}_{\kappa,\lambda}(r)}
\]
is monotone nondecreasing in $r$. By the standard argument as in \cite{Chavel1993}, we conclude that  the function 
\[
\frac{\mu(B_p(r))}{\int^r_0e^{-\Lambda t}\operatorname{sn}^{2n-1}_{\kappa,\lambda}(t)dt}
\]
is monotone nondecreasing.
\end{proof}
\begin{proof}[Proof of Theorem~\ref{thm1.2}]
    	Fix a unit-speed geodesic $\gamma=\gamma_\theta$ emanating
		from $p$. Along $\gamma$, write $q(t)=q(t,\theta)$,
		$\tau(t)=\tau(\gamma(t),v(t))$, and $S(t)=\tau'(t)$.
		By the polar volume formula in the proof of Theorem~1.1,
		it suffices to show that
		\[
		\frac{e^{-\tau(t)}q(t)}
		{\operatorname{sn}_{\kappa,\lambda}^{N-1}(t)}
		\]
		is nondecreasing on $(0,i_p)$.
   With the notation of Lemma~3.3, set
\[
    C(t)=\frac{2n-1}{N-1}
    \left(\frac{B(t)+B^{\mathsf T}(t)}{2}
    -\frac{S(t)}{2n-1}I\right).
\]
Since $(\log q)'=\operatorname{tr}B$, we have
\[
    \frac{d}{dt}\log\bigl(e^{-\tau(t)}q(t)\bigr)
    =\operatorname{tr}B(t)-S(t)
    =\frac{N-1}{2n-1}\operatorname{tr}C(t).
\] 
By Riccati equation for $B(t)$, we obtain
		\[
		\begin{aligned}
			&C'+C^2
			+\frac{2n-1}{N-1}\frac{K+K^{\mathsf T}}{2}
			+\frac{1}{N-1}
			\left(\dot S+\frac{S^2}{2n-N}\right)I\\
			&\quad=\frac{2n-N}{2n-1}
			\left(C-\frac{S}{2n-N}I\right)^2
			-\frac{2n-1}{N-1}
			\left(\frac{B-B^{\mathsf T}}{2}\right)^2.
		\end{aligned}
		\]
		Using the curvature assumption, it implies
		\[
		C'+C^2\geq\kappa I.
		\]
    By the matrix Riccati comparison in \cite{EschenburgHeintze1990}, we have
    \[
    C(t)\ge h_\kappa(t)I.
    \]
    Moreover
    \[
    (\operatorname{tr}C)'+\operatorname{tr}(C^2)-\lambda\ge0.
    \]
    According to Lemma~1 in  \cite{Kura2002}, we have 
    \[\operatorname{tr}C\ge(2n-2)h_{\kappa}+\sqrt{-(\operatorname{tr}C)'+\lambda-(2n-2)h_{\kappa}^2}.\]
    Let $\xi=\operatorname{tr}C-(2n-2)h_\kappa$. It holds that
    \[
   \xi'(t)+\xi^2(t)\ge \lambda-(2n-2)\kappa.
    \]
    The scalar Riccati comparison yields
    \[
    \xi\ge h_{\lambda-(2n-2)\kappa}.
    \]
    Then
    \[
    (\log (e^{-\tau (t)}q(t)))'=\frac{N-1}{2n-1}\operatorname{tr}C\ge\frac{N-1}{2n-1}\left( (2n-2)h_\kappa+h_{\lambda-(2n-2)\kappa}\right)=(\log \operatorname{sn}^{N-1}_{\kappa,\lambda}(t))'.
    \]        
     Hence, we complete this proof.
\end{proof}
\section{Growth of the fundamental group}
In this section, we apply the volume comparison theorems established
in the previous section to study the growth of the fundamental group
of compact strongly pseudoconvex K\"ahler--Finsler manifolds.
For this purpose, we first establish the following
Cartan--Hadamard type theorem.

\begin{thm}
Let $(M^n,F,d\mu)$ be a connected, geodesically complete,
strongly pseudoconvex K\"ahler--Finsler manifold equipped with
an arbitrary volume measure $d\mu$.
Fix $p\in M$. Suppose that along every unit-speed geodesic
$\gamma$ emanating from $p$, either
\begin{equation}
    \operatorname{Re}\langle\mathcal K_v U,U\rangle_v
    \leq 0
\end{equation}
or, for some $1<N<2n$,
\begin{equation}
    \operatorname{Re}\langle\mathcal K_v U,U\rangle_v
    +\frac{1}{2n-1}
    \left(\dot S(v)+\frac{S^2(v)}{2n-N}\right)
    \langle U,U\rangle_v
    \leq 0
\end{equation}
holds for all $U\in\mathcal N_v$, where
$v=v(t)=(\dot\gamma(t))^{1,0}$.
Then the exponential map
\[
    \exp_p:T_{\mathbb R,p}M\longrightarrow M
\]
is a universal covering map. In particular, if $M$ is simply
connected, then $\exp_p$ is a global diffeomorphism.
\end{thm}
\begin{proof}
    	We first show that $\exp_p$ is nonsingular everywhere.
	Fix a unit-speed geodesic $\gamma$ emanating from $p$
	and retain the notation of Section~3. Set
	\[
	f(t)=
	\begin{cases}
		0, & \text{under (4.1)},\\[4pt]
		\displaystyle\frac{S(v(t))}{2n-1},
		& \text{under (4.2)}.
	\end{cases}
	\]
	In either case, the curvature assumption implies
	\[
	\frac{K+K^{\mathsf T}}{2}
	\leq -(f'+f^2)I.
	\]
    	Suppose that $A(t_0)$ is singular for some $t_0>0$.
	Then there exists a nonzero vector
	$\xi\in\mathbb R^{2n-1}$ such that $A(t_0)\xi=0$.
	Setting $U(t)=A(t)\xi$, we have
	\[
	U''+KU=0,\qquad
	U(0)=U(t_0)=0,\qquad U'(0)=\xi.
	\]
	Integration by parts yields
	\begin{align*}
		0
		&=\int_0^{t_0}
		\left(|U'|^2-\langle KU,U\rangle\right)dt\\
		&\geq\int_0^{t_0}
		\left(|U'|^2+(f'+f^2)|U|^2\right)dt\\
		&=\int_0^{t_0}|U'-fU|^2dt
		\geq 0.
	\end{align*}
	Thus $U'=fU$, which contradicts $U'(0)=\xi\neq0$.
	Consequently, $A(t)$ is nonsingular for all $t>0$.
	Together with Lemma~3.1, this implies that $\exp_p$
	is nonsingular everywhere.
	
	By Lemma~2.4, $F$ is a K\"ahler--Berwald metric.
	It follows from \cite[Theorem~4.1]{Aikou1995} that
	there exists a Hermitian metric $g$ on $M$ whose
	Chern connection has coefficients $\Gamma^i_{j;k}$.
	Since $\Gamma^i_{j;k}=\Gamma^i_{k;j}$, $g$ is K\"ahler.
	Hence $F$ and $g$ have the same parametrized geodesics.
	In particular, $g$ is complete and
	\[
	\exp_p^F=\exp_p^g.
	\]
	Since $p$ has no conjugate points with respect to $g$,
	the classical covering theorem in Riemannian geometry
	implies that $\exp_p^g$ is a universal covering map.
	In particular, if $M$ is simply connected, then
	$\exp_p^F$ is a global diffeomorphism.
\end{proof}

We now apply Theorems~1.1 and~1.2 to obtain two criteria
for exponential growth of the fundamental group.
The key idea is to compare the volume of a ball in the
universal cover with the number of translates of a
fundamental domain that meet the ball.
This argument goes back to Milnor~\cite[Theorem~2]{Milnor1968}
and was adapted to real Finsler manifolds by Wu and
Xin~\cite[Theorem~8.2]{WuXin2007}. We omit the details here.

Let $(M^n,F)$ be a compact connected
strongly pseudoconvex K\"ahler-Finsler manifold equipped with
an arbitrary volume measure $d\mu$, and fix $p\in M$.

\begin{thm}
	Suppose that the curvature bounds in (1.1) and (1.2) hold for all
	$t\geq0$ along every unit-speed geodesic emanating from $p$,
	with $\lambda\geq(2n-1)\kappa\geq0$ and $\Lambda\geq0$.
	If
	\[
	(2n-2)\sqrt{\kappa}
	+\sqrt{\lambda-(2n-2)\kappa}>\Lambda,
	\]
	then the fundamental group of $M$ grows at least exponentially.
\end{thm}
\hfill $\Box$
\begin{thm}
	Let $1<N<2n$ and $\lambda\geq(2n-1)\kappa\geq0$.
	Suppose that the weighted curvature bounds in (1.3) and (1.4)
	hold for all $t\geq0$ along every unit-speed geodesic
	emanating from $p$.
	If $\lambda>0$, then the fundamental group of $M$ grows at least exponentially.
\end{thm}
\hfill $\Box$

\section*{Declaration of generative AI use}

During the preparation of this manuscript, the authors used
OpenAI's Codex to assist with literature searches, improve
the English exposition, check mathematical notation, and
explore and refine certain mathematical arguments.
The authors take full responsibility for the mathematical
results, proofs, references, and the final content of the
manuscript.

\end{document}